\documentclass[11pt,a4paper]{article}
\usepackage[margin=26mm,top=24mm,bottom=24mm,headsep=15pt,footskip=27pt]{geometry}
\usepackage[T1]{fontenc}
\input{glyphtounicode}
\usepackage{lmodern,microtype,amsmath,amssymb,amsthm,mathtools}
\usepackage{xcolor,booktabs,graphicx,tikz,caption,fancyhdr}
\usepackage[hidelinks,pdfencoding=auto]{hyperref}
\newcommand{\paperauthors}{Pierfrancesco Dionigi and Giulio Zucal}
\hypersetup{pdfauthor={\paperauthors},pdftitle={Rainbow Commonness and Uncommonness of Paths},pdfsubject={31 December 2026}}
\newcommand{\E}{\mathbb E}
\newcommand{\Prob}{\mathbb P}
\newcommand{\W}{\mathbf W}
\newcommand{\norm}[1]{\lVert#1\rVert}

\newtheorem{maintheorem}{Theorem}

\newtheorem{theorem}{Theorem}[section]
\newtheorem{lemma}[theorem]{Lemma}
\newtheorem{corollary}[theorem]{Corollary}
\newcommand{\ind}{\mathbf 1}
\newcommand{\edge}[1]{\mathrel{\overset{#1}{\rule[0.5ex]{1.6em}{0.4pt}}}}

\usepackage{orcidlink}
\begin{document}

\thispagestyle{plain}
\begingroup\linespread{0.965}\selectfont
\renewenvironment{abstract}{\small\medskip\centerline{\bfseries\abstractname}\smallskip
\begin{list}{}{\setlength{\leftmargin}{1.5em}\setlength{\rightmargin}{1.5em}\setlength{\topsep}{0pt}}\item\relax}{\end{list}}
\begingroup\centering
{\LARGE\bfseries Rainbow Commonness and Uncommonness of Paths\par}
\medskip
{\large Pierfrancesco Dionigi\,\orcidlink{0000-0003-2180-8669}{\textsuperscript{*}}
and Giulio Zucal\,\orcidlink{0009-0000-8261-1291}{\textsuperscript{\(\dagger\)}}\par}
\smallskip
{\small31 December 2026\par}
\endgroup
\begingroup
\renewcommand{\thefootnote}{\fnsymbol{footnote}}
\footnotetext[1]{{Corresponding author. National University of Singapore, Singapore.
\href{mailto:probablypier@outlook.it}{\texttt{probablypier@outlook.it}}}}
\footnotetext[2]{{Max Planck Institute of Molecular Cell Biology and Genetics, and Center for Systems Biology, Dresden, Germany. \href{mailto:zucal@mpi-cbg.de}{\texttt{zucal@mpi-cbg.de}}}}
\endgroup
\begingroup
\begin{abstract}
We study the rainbow commonness property of arbitrarily long
paths. In particular, we determine which paths have their rainbow density
maximized by uniform independent edge colouring at every admissible number
of colours. We prove that a path is rainbow common if and only if it has
at most four vertices: every longer path is uncommon when the number of
colours equals its number of edges. The classification disproves the conjecture
of Bates et al.~\cite[Conjecture~1]{Bates} that all forests are rainbow common and proves
the conjecture of De Silva et al.~\cite[Section~5]{DeSilva} that $P_4$ is
$3$-rainbow common.
Moreover, we show that $P_5$ is $4$-rainbow uncommon but
$q$-rainbow common for every $q\ge5$, demonstrating that rainbow uncommonness need
not persist as the number of colours increases. This also disproves the
conjecture of De Silva et
al.~\cite[Conjecture~5.2]{DeSilva} that uncommonness propagates from $q$ to $q+1$.
We apply these results to families of coloured exponential random graph models whose
large samples resemble independent uniform edge-colourings of the complete graph
in coloured cut distance.
\end{abstract}
\small\noindent\hspace*{1.5em}\textit{MSC 2020.} Primary 05C35. Secondary 05C15, 05C55, 05C80, 05D40.\par
\endgroup

\section*{{Introduction}}
\pdfbookmark[1]{Introduction}{intro}
{Extremal questions about the densities of prescribed patterns
in edge-coloured graphs are central to Ramsey theory.
One classical question concerns monochromatic copies.
A graph is $k$-common if independent uniform $k$-colouring of the complete graph
asymptotically minimizes its monochromatic copy density.
Kr\'al' et al.~\cite[Theorem~2]{KralCommon} proved that being $k$-common
for every $k\ge2$ is equivalent to the Sidorenko property.
They proved this equivalence using graphons, representing each colour by a
symmetric measurable function and counting copies through homomorphism densities.}

{Razborov's flag-algebra formalism~\cite{RazborovFlags} has been used
to study the corresponding extremal problem for rainbow copies.
An edge-coloured graph is \emph{rainbow} when all its edge colours are distinct.
Balogh et al.~\cite{BaloghTriangles} used flag algebras and stability arguments
to determine the asymptotic maximum density $2/5$ of rainbow triangles in
three-coloured complete graphs. For related work, see
{\cite{BaloghK4,ChaoYuEntropy,ChaoYuKK,ErdosHajnal}}.}

{For a fixed graph $H$ and a fixed number of colours, how large a fraction of
{its injective copies in $K_n$ can be rainbow as $n\to\infty$?
This is the anti-Ramsey multiplicity problem of De Silva et al.~\cite{DeSilva}.}
When does independent uniform edge colouring attain this maximum?}

{Let $H$ be a finite simple graph with $m\ge1$ edges. In a uniform
independent $q$-colouring, its probability of being rainbow is}
{\[
 U_{H,q}=\frac{(q)_m}{q^m},\qquad (q)_m=q(q-1)\cdots(q-m+1).
\]}
{We consider $q\ge m$, the \emph{admissible} palette sizes.
We call $H$ \emph{$q$-rainbow common} if this benchmark is the limiting
maximum proportion of rainbow injective copies over all $q$-colourings of $K_n$
as $n\to\infty$.
Otherwise $H$ is \emph{$q$-rainbow uncommon}. We say $H$ is \emph{rainbow
common} if it is $q$-rainbow common for every admissible $q$.}

{De Silva et al.~\cite[Definition~2.4]{DeSilva} call the
fixed-colour property \emph{$q$-anti-commonness}. We use the terminology of
Sun~\cite{Sun}. {De Silva et al.\ proved that stars and disjoint unions of
stars are rainbow common~\cite[Lemma~3.3 and Theorem~3.4]{DeSilva}.}
Sun proved that any graph containing a cycle is $q$-rainbow uncommon for
every admissible $q$~\cite[Theorem~2 and Corollary~3]{Sun}. Bates et
al.~\cite{Bates} gave explicit constructions showing uncommonness for
triangles at every admissible palette and for larger cliques at sufficiently
large palettes.}

\par\endgroup
\par
{In this work we focus on the rainbow commonness of path graphs.
Throughout, $P_\ell$ denotes the path on $\ell$ vertices, with
$\ell-1$ edges. Our first main result gives a complete classification
of rainbow-common paths.}

\begingroup
\begin{maintheorem}\label{thm:classification}
For every $\ell\ge2$, the path $P_\ell$ is rainbow common if and only if $\ell\le4$.
{For every $\ell\ge5$, $P_\ell$ is $(\ell-1)$-rainbow uncommon.}
\end{maintheorem}
\endgroup
{For paths on at least five vertices, Theorem~\ref{thm:classification}
settles the case in which the number of colours equals the number of edges.
What happens when more colours are available? For $P_5$ we give a
complete answer.}
\begin{maintheorem}\label{thm:P5many}
Among the admissible palette sizes $q\ge4$, the path $P_5$ is
$q$-rainbow common if and only if $q\ge5$.
\end{maintheorem}

{Theorems~\ref{thm:classification} and~\ref{thm:P5many} answer
several questions from the rainbow commonness literature.
We prove that $P_4$ is $q$-rainbow common for every $q\ge3$,
settling the three-colour conjecture of De Silva et al.~\cite[Section~5]{DeSilva}.
Bates et al.~\cite[Conjecture~1, p.~256]{Bates} conjectured that a graph
is rainbow common if and only if it is a forest.
Being a forest is necessary for rainbow commonness~\cite[Theorem~2 and
Corollary~3]{Sun}. Theorem~\ref{thm:classification} disproves sufficiency
{by giving a counterexample for each $P_\ell$ with $\ell\ge5$ at $q=\ell-1$.}
De Silva et al.~\cite[Conjecture~5.2]{DeSilva} conjectured that a
$q$-rainbow uncommon graph is also $(q+1)$-rainbow uncommon.
Theorem~\ref{thm:P5many} refutes this implication since $P_5$ is
$4$-rainbow uncommon and $5$-rainbow common.}

\paragraph{{Graph limits and rainbow commonness.}}
{To prove these results we use the edge-coloured extension of
the dense graph limit framework of Lov\'asz and Szegedy~\cite{LSDense} and
Borgs et al.~\cite{BCLSVI,BCLSVII}, as developed in \cite{LovaszGraphLimits}.
For coloured or weighted graphs, an edge decoration records a colour or a
weight rather than just presence or absence. The measure-valued limit
description is already explicit in Lov\'asz and Szegedy's theory of compact
decorated graphs \cite[Definition~2.4 and Example~2.8]{LSDecorated}, where
a symmetric measurable kernel assigns a probability measure on the
decoration space to each pair of vertex positions. Their framework includes
finite edge colours and bounded real weights. An early related construction
is the multigraphon of Kolossv\'ary and R\'ath \cite{KolossvaryRath},
which assigns a distribution of edge multiplicities to each pair.
Kunszenti-Kov\'acs, Lov\'asz and Szegedy \cite{BanachDecorated} developed
a broader theory of Banach space decorated graphs and unbounded kernels.

Abraham, Delmas and Weibel \cite{ADWProbability} developed the metric and
sampling theory of probability graphons for decorations in general Polish
spaces. Zucal \cite{ZucalRight} established the equivalent right-convergence
viewpoint through quotient sets and overlay {functionals. Zucal
\cite{ZucalPVariables} also related probability graphons to $P$-variables
and an action-type convergence metric.} For multiple edge relations, Ganguly and
Bhattacharya \cite[Section~10]{GangulyBhattacharyaMultiplex} explain how
multiplexons fit into the decorated/probability-graphon framework by recording
the set of layers present on each pair. Dionigi and Zucal \cite{DionigiZucalLDP}
established a large-deviation principle for independent edge decorations
with a common law on a compact Polish space.

The Aldous--Hoover representation of exchangeable arrays
\cite{AldousArrays,HooverArrays} provides an earlier probabilistic foundation
for sampling such random edge decorations from latent variables.
We use the finite-colour case, in which the probability measure at each pair
is a vector in the colour simplex. This lets us express rainbow densities
as integrals and compare them with uniform independent colouring.}

\par
{For a palette of $q$ colours,} {let $[q]=\{1,\ldots,q\}$ and let
\[
 \Delta_{q-1}=\left\{(p_1,\ldots,p_q)\in[0,1]^q:
                 \sum_{i=1}^q p_i=1\right\}
\]
be the probability simplex. A \emph{$q$-colour probability graphon} is a
measurable map $\mathbf W:[0,1]^2\to\Delta_{q-1}$ satisfying
$\mathbf W(x,y)=\mathbf W(y,x)$ almost everywhere. We write
$\mathbf W=(W_1,\ldots,W_q)$ for its coordinates.}

{Choose independent uniform vertex positions $X_u\in[0,1]$, one for each
$u\in V(H)$.} Conditional on these positions, assign colours independently
to the edges of $H$, giving $uv$ colour $i$ with probability $W_i(X_u,X_v)$.
The probability of a rainbow copy is
{\[
 R_{H,q}(\mathbf W)=
 \sum_{\sigma:E(H)\hookrightarrow[q]}
 \int_{[0,1]^{V(H)}}\prod_{uv\in E(H)}
 W_{\sigma(uv)}(x_u,x_v)\prod_{u\in V(H)}dx_u.
\]}
Here the sum runs over the injective assignments of colours to the edges.
The constant graphon $\mathbf U^{(q)}=(1/q,\ldots,1/q)$ gives $U_{H,q}$.

Write $d_i(x)=\int_0^1 W_i(x,y)\,dy$. We call $\mathbf W$
\emph{colour-regular} if $d_i(x)=1/q$ for every $i$ and almost every $x$.
For $P_4$ with $q\ge3$ and $P_5$ with $q\ge5$, Theorems~\ref{thm:P4}
and~\ref{thm:positive5} show that precisely the colour-regular graphons
attain the uniform benchmark.

\paragraph{{Relation with finite colourings.}}
The finite definition of $q$-rainbow commonness is equivalent to
$R_{H,q}(\mathbf W)\le U_{H,q}$ for every $\mathbf W$.
{Indeed, let $G$ be a complete graph on $n$ vertices with edge
colours in $[q]$. Partition $[0,1]$ into $n$ equal
intervals $I_u$, one per vertex. With $\boldsymbol e_i$ the $i$th unit
vector, define the step graphon on $I_u\times I_v$ by}
\begingroup
\begin{equation*}
 \tag{I.1}\label{eq:step-graphon}
 \W_G(x,y)=
 \begin{cases}
  \boldsymbol e_i, & u\ne v\ \text{and } uv\text{ has colour }i,\\
  {(1/q,\ldots,1/q)=\mathbf U^{(q)},} & u=v.
 \end{cases}
\end{equation*}
\endgroup
The graphon density differs from the proportion
of rainbow injective copies by $O_H(1/n)$, since the two experiments agree
unless two sampled positions fall in the same interval.
Conversely, a $K_n$ sampled from $\W$ has expected rainbow injective-copy
density $R_{H,q}(\W)$ for every $n\ge |V(H)|$ \cite[Lemma~9]{Sun}.
{Some finite colouring therefore attains at least this density.}
Hence the finite maxima converge to $\sup_{\W} R_{H,q}(\W)$.
Our equality statements concern probability graphons.

\pdfbookmark[2]{Coloured exponential random graphs}{intro-ergm}
\paragraph{{Coloured exponential random graphs.}}
{Bhattacharya, Ganguly and the present authors~\cite{BDGZ} studied
coloured exponential random graph models using edge-decorated graphons and
the large-deviation principle of Dionigi and Zucal~\cite{DionigiZucalLDP}.
Section~\ref{sec:model} treats nonnegative combinations
of rainbow densities of stars, disjoint unions of stars, $P_4$ and $P_5$ in
their common palette ranges. These families exhibit \emph{replica symmetry},
in the terminology of statistical physics. Large samples concentrate in
coloured cut distance around the uniform probability graphon, the unique
free-energy maximizer~\cite[Section~2.1, Corollary~3.4 and Proposition~3.17]{BDGZ}.
Their large-scale structure thus resembles an
independent uniform edge-colouring.}

\paragraph{{Organization.}}
Section~\ref{sec:shortpaths} proves commonness for $P_4$ by relabelling
one outer edge colour. Section~\ref{sec:counterexamples} constructs
counterexamples for every longer path. {In each construction a rainbow copy
of the path in question must return to its starting block.}
Section~\ref{sec:P5many} uses the same relabelling idea to prove commonness
for $P_5$ when $q\ge5$. Section~\ref{sec:model} explains why entropy selects
a unique maximizer in a related random graph model.

\par
\section{Matching the outer colours}\label{sec:shortpaths}
{The paths $P_2$ and $P_3$ are stars and are therefore rainbow common. To complete the positive
direction of Theorem~\ref{thm:classification}, it remains to show that
uniform colouring maximizes the rainbow density of $P_4$ for every
$q\ge3$. Fix a $q$-colour probability graphon $\W$ and write
$R_\ell=R_{P_\ell,q}(\W)$ and $U_\ell=U_{P_\ell,q}$.}

\begin{samepage}{Sample $P_4$ from $\W$, writing the colour of each edge above it.}
\begingroup
\[
  L\edge{A}X\edge{I}Y\edge{B}L'.
\]
The positions \(L,X,Y,L'\) are independent and uniform on \([0,1]\).
Given these positions, the colours are independent. The probabilities
of colour \(i\) are \(W_i(L,X)\) for \(A\), \(W_i(X,Y)\) for \(I\),
and \(W_i(Y,L')\) for \(B\).
\par\endgroup\end{samepage}
{For almost every $x$, the colour of an edge from $x$ to an
independent uniform vertex has law $d(x)=(d_i(x))_{i=1}^q$.
These degree vectors determine the probability of agreement for each
pair of edges. To count rainbow paths we must also account for the
case in which all three colours agree. We do this by relabelling one
outer colour so that both monochromatic and rainbow paths contribute
to the same count.}

\begin{theorem}[Three edges]\label{thm:P4}
For every $q\ge3$, $R_4\le U_4$, with equality exactly when $\W$ is colour-regular.
{In particular, $P_4$ is rainbow common.}
\end{theorem}
\begingroup\begingroup
\begin{proof}
On \(A\ne B\), the cases \(I=A\) and \(I=B\) are disjoint.
Restricting either case to \(A\ne B\) removes exactly \(A=I=B\).
Hence
\begin{equation}
  \begin{aligned}
    R_4
      &=\Prob(A\ne B,\ B\ne I,\ I\ne A)\\
      &=\Prob(A\ne B)-\Prob(A=I)-\Prob(I=B)+2\Prob(A=I=B)\\
      &=1-\Prob(A=B)-\Prob(A=I)-\Prob(I=B)+2\Prob(A=I=B).
  \end{aligned}
  \label{eq:p4-rainbow-count}
\end{equation}
We can calculate \(\Prob(A=B)\), \(\Prob(I=B)\), and \(\Prob(A=I)\)
from the colour degrees. The outer edges use disjoint vertices and
independent edge randomness, so \(A\) and \(B\) are independent.
Averaging over a uniform endpoint gives
\(\Prob(A=i)=\Prob(B=i)=\E d_i(X)\), and hence
\begin{equation}
  \begin{aligned}
    \Prob(A=B)&=\sum_i\Prob(A=i)\Prob(B=i)=\sum_i(\E d_i(X))^2\\
      &{{}=\frac1q+\sum_i\left(\E\left[d_i(X)-\frac1q\right]\right)^2.}
  \end{aligned}
  \label{eq:p4-outer-agreement}
\end{equation}
For adjacent edges, condition on their common vertex. Given \(X\),
\(A,I\) are independent with law \(d(X)\). Given \(Y\), \(I,B\)
are independent with law \(d(Y)\).
{Since \(X\) and \(Y\) are both uniform, the two probabilities
of agreement are equal. Therefore}
\begin{equation}
  \begin{aligned}
    \Prob(A=I)&=\E[\Prob(A=I\mid X)]=\E\sum_i d_i(X)^2,\\
    \Prob(I=B)&=\E[\Prob(I=B\mid Y)]=\E\sum_i d_i(Y)^2,\\
    {\Prob(A=I)=\Prob(I=B)}
      &{{}=\E\sum_i d_i(X)^2
        =\frac1q+\sum_i\E\left[\left(d_i(X)-\frac1q\right)^2\right].}
  \end{aligned}
  \label{eq:p4-adjacent-agreement}
\end{equation}
{In both displays the deviations sum to zero, since \(\sum_i d_i(x)=1\).}
By \eqref{eq:p4-rainbow-count}, it remains to estimate~\mbox{\(\Prob(A=I=B)\)}.

\par
\paragraph{Two match counts after relabelling.}
{We relabel the right outer colour \(B\) and compare it with
\(A\). Given the middle colour \(I\), keep it fixed and arrange the other
\(q-1\) colours in a uniformly random order around a circle, using fresh
randomness. Let \(\pi(I)=I\) and let \(\pi\) send each colour on the
circle to its clockwise successor. A \emph{match} occurs when
\(A=\pi(B)\). Every monochromatic triple matches, and every rainbow
triple has the same chance to match because the successor of \(B\)
is uniform among the other colours on the circle.}

For \(q=4\), fix \(I=1\) and \(B=2\). The two cycles on \(2,3,4\)
below are equally likely. The arrow out of \(2\) gives \(\pi(B)\).
\par\smallskip
{\centering
\setlength{\unitlength}{0.9mm}%
\newcommand{\cycleArrows}
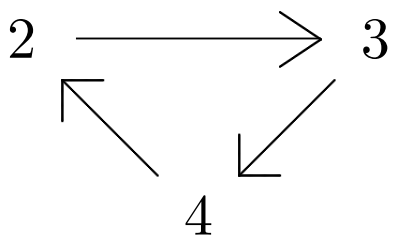
{%
  \begin{picture}(0,0)
    \put(18,22){\rule{18\unitlength}{0.35pt}}
    \qbezier(33,24)(34.5,23)(36,22)
    \qbezier(33,20)(34.5,21)(36,22)
    \qbezier(37,19)(33.5,15.5)(30,12)
    \qbezier(30,15)(30,13.5)(30,12)
    \qbezier(33,12)(31.5,12)(30,12)
    \qbezier(24,12)(20.5,15.5)(17,19)
    \qbezier(17,16)(17,17.5)(17,19)
    \qbezier(20,19)(18.5,19)(17,19)
  \end{picture}%
}
\begin{picture}(130,26)
  \put(14,22){\makebox(0,0){\(2\)}}
  \put(40,22){\makebox(0,0){\(3\)}}
  \put(27,9){\makebox(0,0){\(4\)}}
  \put(0,0){\cycleArrows}
  \put(27,0){\makebox(0,0){\(\pi(B)=3\), match if \(A=3\)}}
  \put(90,22){\makebox(0,0){\(2\)}}
  \put(116,22){\makebox(0,0){\(4\)}}
  \put(103,9){\makebox(0,0){\(3\)}}
  \put(76,0){\cycleArrows}
  \put(103,0){\makebox(0,0){\(\pi(B)=4\), match if \(A=4\)}}
\end{picture}
\par}

Split the matches according to whether \(A=I\). When \(A=I\), the
only way to match is \(B=I\), since \(\pi\) fixes \(I\). When \(A\ne I\),
a match requires \(B\) to differ from both \(I\) and \(A\), so the
triple is rainbow. For each such triple, symmetry of the random order
makes \(A\) one of \(q-2\) equally likely successors of \(B\). For \(q=3\)
there is just one possible successor, and the cycle swaps the two colours
other than \(I\). The two contributions are therefore
\begin{equation}
  \begin{aligned}
    \Prob(A=\pi(B))
      &=\Prob(A=\pi(B),\ A=I)+\Prob(A=\pi(B),\ A\ne I)\\
      &=\Prob(A=I=B)+\frac{\Prob(A\ne B,\ A\ne I,\ B\ne I)}{q-2}\\
      &=\Prob(A=I=B)+\frac{R_4}{q-2}.
  \end{aligned}
  \label{eq:p4-matches}
\end{equation}

{For the second count, apply Lemma~\ref{lem:match}, proved below,
to the middle edge \(XY\) and the permutation \(\pi\).%
\space Given \(X,Y,I,\pi\), \(A\) and \(\pi(B)\) are independent
with laws \(d(X)\) and \(\pi d(Y)\), where \((\pi d(Y))_i=d_{\pi^{-1}(i)}(Y)\). Put
\(K=\E\sum_i\bigl(d_i(X)-d_{\pi^{-1}(i)}(Y)\bigr)^2\).
The lemma and \eqref{eq:p4-adjacent-agreement} give}
\begingroup
\begin{equation}\label{eq:p4-degree-match}
  \begin{aligned}
    \Prob(A=\pi(B))
      &=\E\sum_i d_i(X)^2-\tfrac12K\\
      &=\Prob(A=I)-\tfrac12K .
  \end{aligned}
\end{equation}
\endgroup

Equating this with \eqref{eq:p4-matches} gives
\begin{equation}
  \begin{aligned}
    \Prob(A=I=B)+\frac{R_4}{q-2}
      &=\Prob(A=I)-\frac K2\\
      &=\Prob(I=B)-\frac K2 .
  \end{aligned}
  \label{eq:p4-match-comparison}
\end{equation}

\par
\paragraph{Commonness from the match counts.}
By \eqref{eq:p4-match-comparison}, each adjacent-match probability
minus \(\Prob(A=I=B)\) equals \(R_4/(q-2)+K/2\).
Substituting these into \eqref{eq:p4-rainbow-count} gives
\[
  R_4=1-\Prob(A=B)-\frac{2R_4}{q-2}-K ,
\]
and therefore, writing \(\Prob(A=B)\) as in \eqref{eq:p4-outer-agreement},
\[
  R_4=\frac{q-2}{q}\left(1-\sum_i(\E d_i(X))^2-K\right).
\]
Subtract from \(U_4\) and use \eqref{eq:p4-outer-agreement}
to express the squared overall colour proportions as deviations from \(1/q\).
\begin{equation}
  \begin{aligned}
    U_4-R_4
      &=\frac{q-2}{q}\left[\left(1-\frac1q\right)
          -\left(1-\sum_i(\E d_i(X))^2-K\right)\right]\\
      &=\frac{q-2}{q}\left[\sum_i\left(\E\left[d_i(X)-\frac1q\right]\right)^2+K\right].
  \end{aligned}
  \label{eq:p4-deficit}
\end{equation}

Both terms in the last bracket are nonnegative, so \(R_4\le U_4\).

\paragraph{Equality and colour-regularity.}
If \(R_4=U_4\), both terms in the last bracket of \eqref{eq:p4-deficit} vanish. Thus
\(\E d_i(Y)=1/q\) for every colour \(i\), and \(d(X)=\pi d(Y)\) almost surely.

\emph{Four or more colours.}
Given almost every sampled \(X,Y,I\), the equality \(d(X)=\pi d(Y)\)
holds for every cyclic order of the colours other than \(I\). Indeed,
each order has positive conditional probability. Take any two distinct
colours \(j,k\) other than \(I\), and choose a colour \(i\) distinct from
\(I,j,k\), which is possible since \(q\ge4\). Put \(j\) just before \(i\)
in one cyclic order, and \(k\) just before \(i\) in another. The first
order gives \(d_i(X)=d_j(Y)\), and the second gives \(d_i(X)=d_k(Y)\).
Thus all the entries of \(d(Y)\) other than the \(I\)-th are equal.
Since \(\pi\) permutes those equal entries and fixes \(I\), we have
\(d(X)=d(Y)\) almost surely. Conditioning on \(X\) now gives
\[
  d_i(X)=\E[d_i(Y)\mid X]=\E d_i(Y)=1/q .
\]
Here \(Y\) is independent of \(X\), and the last equality follows from
the vanishing squared deviations in \eqref{eq:p4-deficit}.

\par
\emph{Three colours.}
Here \(\pi\) fixes \(I\) and swaps the two other colours. Applying
this swap twice gives the identity, so \(d(X)=\pi d(Y)\) implies
\(\pi d(X)=d(Y)\). For distinct colours \(i,j,k\) and almost every \(X=x\),
the \(i\)-th entry of \(\pi d(x)\) is \(d_{\pi(i)}(x)\), since
\(\pi^{-1}=\pi\). For \(I=i,j,k\), respectively, this entry is
\(d_i(x),d_k(x),d_j(x)\). Given \(X=x\), those three cases have
probabilities \(d_i(x),d_j(x),d_k(x)\). Since \(Y\) is independent
of \(X\) and \(\E d_i(Y)=1/3\), we obtain
\[
  \frac13=\E[d_i(Y)\mid X=x]=\E[d_{\pi(i)}(x)\mid X=x]
    =d_i(x)^2+2d_j(x)d_k(x).
\]
Subtract the equation for \(j\) from that for \(i\). Factoring and using
\(d_i(x)+d_j(x)+d_k(x)=1\) gives
\[
  (d_i(x)-d_j(x))(d_i(x)+d_j(x)-2d_k(x))
    =(d_i(x)-d_j(x))(1-3d_k(x))=0 .
\]
For these equations to hold, if \(d_i(x)\ne d_j(x)\) then \(d_k(x)=1/3\).
The degrees sum to one, so \(d_i(x)+d_j(x)=2/3\). If either degree
were \(1/3\), both would be \(1/3\). Thus \(d_i(x)\ne d_k(x)\), and
applying the same factorization to \(i,k\) forces \(d_j(x)=1/3\), a
contradiction. All three degrees therefore equal \(1/3\).

Conversely, if \(\W\) is colour-regular, both terms in the last bracket
of \eqref{eq:p4-deficit} vanish, so equality holds.
\end{proof}
\endgroup
\endgroup

{The degree-law calculation used for \(P_4\) extends to any
path \(P_{m+1}\) with \(m\ge3\) edges. The interior is the subpath left
after deleting the two end vertices \(L,L'\) and their incident edges.}
{
\[
 L\edge{A}\underbrace{X\mathbin{-}\cdots\mathbin{-}X'}_{\text{interior subpath}}\edge{B}L'.
\]}
{Revealing the interior means conditioning on the sampled
vertex positions and edge colours on the bracketed subpath.
Choose \(\pi\) using this information and fresh randomness before
observing the outer colours.
As for \(P_4\), relabel the right outer colour \(B\) by \(\pi(B)\)
and count a match when \(A=\pi(B)\).}
\begin{lemma}[Outer colours]\label{lem:match}
On $P_{m+1}$ with $m\ge3$ edges, reveal the interior vertex positions and
the colours of the edges between consecutive interior vertices. Let $X,X'$
be the ends of the exposed subpath and $A,B$ the outer colours incident
to $X,X'$, respectively. Choose {a permutation $\pi$ of $[q]$} using only the
revealed information and fresh randomness. Then, {with the Euclidean norm,}
\[
 \Prob(A=\pi(B))=\E\norm{d(X)}^2-\tfrac12\E\norm{d(X)-\pi d(X')}^2 .
\]
For $q\ge m$, {suppose that whenever the interior is rainbow, $\pi$ acts
on the unused colours as a uniformly random cycle.} Each rainbow path
then matches with probability
$1/(q-m+1)$.
\end{lemma}
\begin{proof}
Given the interior and $\pi$, the outer colours are independent with
laws $v=d(X)$ and $w=d(X')$. With $(\pi w)_i=w_{\pi^{-1}(i)}$,
\begin{equation}\label{eq:match-bound}
 \Prob(A=\pi(B)\mid\text{interior},\pi)=\sum_i v_i w_{\pi^{-1}(i)}
 =\tfrac12\big(\norm v^2+\norm w^2-\norm{v-\pi w}^2\big).
\end{equation}
Average and use that $X,X'$ are both uniform. For a fixed rainbow
path, $B$ has $q-m+1$ equally likely successors among the unused
colours. Exactly one is $A$.
\end{proof}
The first identity holds for any number of colours. {In
Section~\ref{sec:counterexamples} we will see its two-label form on
a four-edge path, with each label specifying a palette.}

\par
{\section{Counterexamples for paths on at least five vertices}\label{sec:counterexamples}
To complete the proof of Theorem~\ref{thm:classification}, it suffices
to show that for each $m\ge4$ uniform colouring fails to maximize the
rainbow density of $P_{m+1}$ for at least one admissible number of
colours. We use exactly $m$ colours, the fewest possible.
Under uniform independent colouring, the $m^m$ colour sequences along
the path are equally likely and precisely the $m!$ permutations are
rainbow. Our aim is to exceed the probability $U_{m+1}=m!/m^m$.

Partition $[0,1]$ into blocks and give the vertices of $K_n$ independent
uniform positions in $[0,1]$. Given these positions, colour the edges
independently according to the blocks of their endpoints. The probability
$R_{m+1}$ that a fixed copy is rainbow is the expected proportion of
rainbow copies, so some colouring attains at least this proportion
for every $n\ge m+1$.

Two blocks suffice for $m\ge5$. We shall see why the construction
fails at four colours and how splitting one block in two resolves
the case of $P_5$.

\subsection{The two-block construction}
Reserve two colours for edges between the blocks and the other $m-2$
for edges within them. A rainbow path must use every colour once, so
it must cross exactly twice and return to its starting block. One way to get two crossings
is to visit the smaller block just once, at an interior vertex. We
therefore choose its mass so that we expect about one visit.

\begin{theorem}\label{thm:longpaths}
For every $m\ge5$, the path $P_{m+1}$ is $m$-rainbow uncommon.
\end{theorem}
\begin{proof}
Take blocks $A,B$ of masses $\alpha=(m-1)/m$ and $\beta=1/m$.
Choose each edge colour uniformly from $\{m-1,m\}$ for crossings and
from $\{1,\ldots,m-2\}$ otherwise. Record the blocks of the successive
vertices as a word, as in Figure~\ref{fig:giulio-twoblock}. The expected
number of occurrences of $B$ is $(m+1)/m$.
\begin{center}
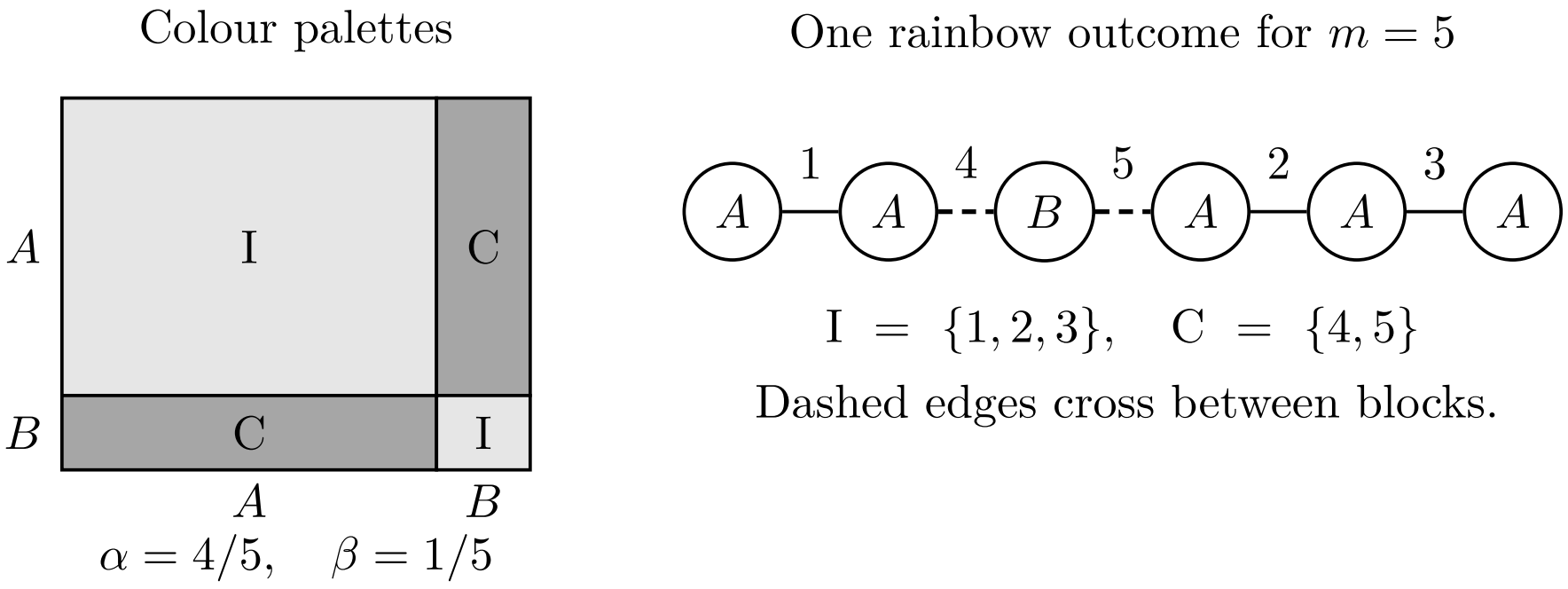

\begin{tikzpicture}[x=.97cm,y=.77cm,draw=black,text=black,
 every node/.style={font=\small},line width=.7pt]
\node at (1.8,4.25) {Colour palettes};
\filldraw[fill=black!10] (0,.72) rectangle (2.88,3.6);
\filldraw[fill=black!35] (2.88,.72) rectangle (3.6,3.6);
\filldraw[fill=black!35] (0,0) rectangle (2.88,.72);
\filldraw[fill=black!10] (2.88,0) rectangle (3.6,.72);
\node at (1.44,2.16) {$\mathrm I$};
\node at (3.24,2.16) {$\mathrm C$};
\node at (1.44,.36) {$\mathrm C$};
\node at (3.24,.36) {$\mathrm I$};
\node at (1.44,-.3) {$A$}; \node at (3.24,-.3) {$B$};
\node at (-.3,2.16) {$A$}; \node at (-.3,.36) {$B$};
\node at (1.8,-.85) {$\alpha=4/5,\quad\beta=1/5$};
\begin{scope}[xshift=5cm]
\node at (3,4.25) {One rainbow outcome for $m=5$};
\foreach \j/\lab in {0/A,1/A,2/B,3/A,4/A,5/A} {
 \node[circle,draw=black,fill=white,minimum size=6mm]
 (u\j) at (1.2*\j,2.5) {$\lab$};
}
\draw (u0)--node[above=3pt] {$1$}(u1);
\draw[densely dashed,line width=1pt] (u1)--node[above=3pt] {$4$}(u2);
\draw[densely dashed,line width=1pt] (u2)--node[above=3pt] {$5$}(u3);
\draw (u3)--node[above=3pt] {$2$}(u4);
\draw (u4)--node[above=3pt] {$3$}(u5);
\node[align=center,text width=6.3cm] at (3,1)
 {$\mathrm{I}=\{1,2,3\},\quad \mathrm{C}=\{4,5\}$\\[4pt]
 Dashed edges cross between blocks.};
\end{scope}
\end{tikzpicture}
\captionof{figure}{For $m=5$ the word $AABAAA$ determines which edges
cross (dashed). Given this word the probability of a rainbow path is
$\tfrac12\cdot 3!/3^3=1/9$.}
\label{fig:giulio-twoblock}
\end{center}
Let $N$ count the changes of letter in the random block word. Given
a word with $N=2$, the two crossing colours differ with probability
$1/2$. Independently, the other edges must receive a permutation of the
remaining colours. Hence
\[
 R_{m+1}=\Prob(N=2)\,\frac12\,\frac{(m-2)!}{(m-2)^{m-2}}.
\]

To count words with two crossings, fix the number $k$ of visits to
$B$, where $1\le k\le m$. A word starting in $A$ has the form
\[
 \underbrace{A\cdots A}_{i}\;
 \underbrace{B\cdots B}_{k}\;
 \underbrace{A\cdots A}_{m+1-k-i},
 \qquad 1\le i\le m-k.
\]
There are $m-k$ ways to split the visits to $A$ between the two ends.
Starting in $B$ instead, we split the $k$ visits to $B$ in $k-1$ ways.
For every $k$ this gives $(m-k)+(k-1)=m-1$ words, each of probability
$\alpha^{m+1-k}\beta^k$. Summing the geometric progression gives
\[
 \Prob(N=2)=(m-1)\sum_{k=1}^m\alpha^{m+1-k}\beta^k
 =(m-1)\alpha\beta\,\frac{\alpha^m-\beta^m}{\alpha-\beta}.
\]
Dividing $R_{m+1}$ by $m!/m^m$ and substituting the block masses gives
\[
\begin{aligned}
 \frac{R_{m+1}}{U_{m+1}}
 &=\frac{m^m}{2m(m-1)(m-2)^{m-2}}\,\Prob(N=2)\\
 &=\frac12\left(1+\frac1{m-2}\right)^{m-2}
 \frac{(m-1)^3}{m^2(m-2)}
 \left(1-\frac1{(m-1)^m}\right).
\end{aligned}
\]
At $m=5$ this ratio is $682/675>1$. Each factor after $1/2$ increases
with $m$. For the first, apply the arithmetic--geometric mean inequality
to $r=m-2$ copies of $1+1/r$ and one copy of $1$. Raising both sides
to the power $r+1$ gives
\[
 (1+1/r)^r < (1+1/(r+1))^{r+1}.
\]
The middle factor has logarithmic derivative
$(m-4)/(m(m-1)(m-2))>0$. The last increases because $(m-1)^m$ does.
\end{proof}

\subsection{The obstruction at four colours}
\begingroup
\setlength{\abovedisplayskip}{5pt plus 2pt minus 2pt}
\setlength{\belowdisplayskip}{5pt plus 2pt minus 2pt}
\setlength{\belowdisplayshortskip}{3pt plus 2pt minus 1pt}
At $m=4$ the masses $3/4$ and $1/4$ give $R_5/U_5=15/16$. We would like to
exceed $U_5$ by varying the block masses or changing which edges use $\{3,4\}$.

Call $\{3,4\}$ red and $\{1,2\}$ blue. So far the red edges have been
exactly the crossings. Now allow any red-blue probability graphon to
assign the palettes. Given the vertex positions, each edge receives
its label independently, with a red probability determined by its
endpoints. Draw the colours independently from a fixed distribution
within each palette.

Let $K$ count the red edges on $P_5$. A rainbow path must have $K=2$,
and the two draws from each palette must differ. Two independent draws
from a distribution $(u,1-u)$ differ with probability $2u(1-u)\le1/2$.
For any labelling with $K=2$ the rainbow probability is at most $1/4$. Thus
\[
 R_5\le\tfrac14\Prob(K=2),
\]
with equality for uniform draws. To exceed $U_5=3/32$ we would need
$\Prob(K=2)>3/8$.

The following lemma, which may be of independent interest, explains
why the two-block construction cannot exceed $U_5$. It gives a sharp
upper bound on $\Prob(K=2)$ in terms of the red edge density.

Split the path at $Y$ into two arms and reveal the three interior
positions $X,Y,X'$ and the two inner labels.
\[
 L\edge{\text{outer}}X\edge{\text{inner}}Y\edge{\text{inner}}X'\edge{\text{outer}}L'
\]
Let $T,T'$ be the conditional probabilities that the outer edge repeats
the inner label on the left and right arms, respectively.

\begin{lemma}[Two edges of each palette]\label{lem:balance}
If $p$ is the probability that an edge is red, then
\[
 \Prob(K=2)=\tfrac32p(1-p)-\tfrac34\E[(T-T')^2]\le\tfrac38.
\]
\end{lemma}
\begin{proof}
We count pairs of edges with different labels, then use the two arms
to compute the probability that $K$ is odd.

There are $K(4-K)$ red-blue pairs of edges, four if $K=2$, three if
$K$ is odd and none otherwise. Each of the three adjacent pairs differs
in label with the same probability $b$. Each of the three disjoint
pairs differs with probability $2p(1-p)$ by independence. Hence
\[
 4\Prob(K=2)+3\Prob(K\text{ odd})=3b+6p(1-p).
\]
An arm has one red edge exactly when its label changes. Thus $K$ is odd
when exactly one arm changes. Given the revealed information the outer
edges use independent endpoints and draws, so the conditional probability is
\[
 T(1-T')+(1-T)T'=T(1-T)+T'(1-T')+(T-T')^2.
\]
To average $T(1-T)$, draw an edge from $X$ to a fresh uniform vertex.
Given the revealed information, this edge and $XL$ repeat the label
of $XY$ independently with probability $T$ each. Their labels differ
with probability $2T(1-T)$. Unconditionally they form an adjacent
pair, so $\E[T(1-T)]=b/2$. The right arm supplies the other $b/2$. Thus
\[
 \Prob(K\text{ odd})=b+\E[(T-T')^2].
\]
Substitution cancels $3b$ in the pair count. This gives the identity,
and $p(1-p)\le1/4$ gives the bound.
\end{proof}

\endgroup
The same comparison between the repeat probabilities on the two arms
will play a role in the proof of Theorem~\ref{thm:positive5}.

This parity calculation is the matching argument of Lemma~\ref{lem:match}
with two labels. If the inner labels differ, interchange red and blue
on the right outer edge. The outer labels now match exactly when both
arms repeat or both change, that is, when $K$ is even.

Under the two-block rule an arm repeats its label exactly when it
crosses twice or never, that is, when its endpoints lie in the same block.
Thus $T$ and $T'$ both equal the mass of the block containing $Y$.
This attains the bound $\tfrac32p(1-p)$ for every $p$, since
$p=2\alpha\beta$ ranges over $[0,1/2]$ as the masses vary, and
exchanging labels gives the rest.

Equal blocks give $\Prob(K=2)=3/8$, so uniform draws within the palettes
attain $U_5=3/32$. No change in the rule assigning the palettes can
improve on this as long as we draw independently from fixed distributions
within them.

\subsection{The triangle construction}
By Lemma~\ref{lem:balance}, at most $3/8$ of all paths have two edges of
each palette. To exceed $U_5=3/32$, more than a quarter of these paths
must be rainbow. We keep the crossings red and use the endpoints of
each edge to choose its colour within the palette.

Start with blocks of masses $2/3$ and $1/3$. Split the larger block
into equal parts $A,B$ and call the smaller block $C$. We can now
distinguish the red edges meeting $A$ from those meeting $B$, and the
blue edges joining $A$ to $B$ from those within a single block.

\begin{theorem}\label{thm:P5four}
The path $P_5$ is $4$-rainbow uncommon.
\end{theorem}
\begin{proof}
Give red edges colour $3$ if they meet $A$ and colour $4$ if they meet $B$.
Give the blue edges between $A$ and $B$ colour $2$ and those within
a block colour $1$. Each side of the triangle now has its own colour.
\begin{center}
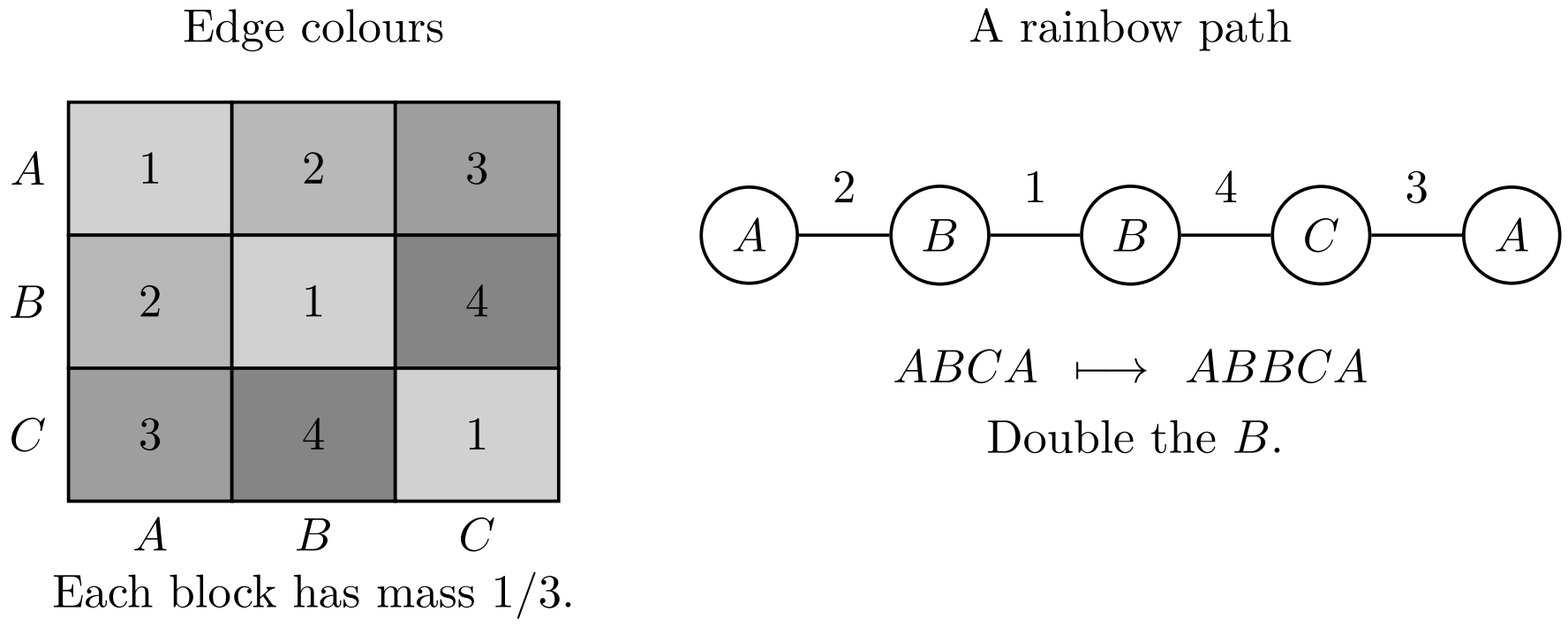

\begin{tikzpicture}[x=1.02cm,y=.83cm,draw=black,text=black,
 every node/.style={font=\small},line width=.7pt]
\node at (1.8,4.25) {Edge colours};
\foreach \xx/\yy/\cc in {0/2.4/1,1.2/2.4/2,2.4/2.4/3,
0/1.2/2,1.2/1.2/1,2.4/1.2/4,0/0/3,1.2/0/4,2.4/0/1} {
 \pgfmathtruncatemacro{\shade}{8+\cc*10}
 \filldraw[fill=black!\shade,draw=black]
 (\xx,\yy) rectangle +(1.2,1.2);
 \node at (\xx+.6,\yy+.6) {$\cc$};
}
\foreach \lab/\pos in {A/.6,B/1.8,C/3} {
 \node at (\pos,-.3) {$\lab$};
}
\foreach \lab/\pos in {A/3,B/1.8,C/.6} {
 \node at (-.3,\pos) {$\lab$};
}
\node at (1.8,-.85) {Each block has mass $1/3$.};
\begin{scope}[xshift=5.1cm]
\node at (2.8,4.25) {A rainbow path};
\foreach \j/\lab in {0/A,1/B,2/B,3/C,4/A} {
 \node[circle,draw=black,fill=white,minimum size=7mm]
 (v\j) at (1.4*\j,2.4) {$\lab$};
}
\foreach \a/\b/\c in {0/1/2,1/2/1,2/3/4,3/4/3} {
 \draw (v\a)--node[above=3pt] {$\c$}(v\b);
}
\node[align=center,text width=6cm] at (2.8,.9)
 {$ABCA \longmapsto ABBCA$\\[3pt]
 Double the $B$.};
\end{scope}
\end{tikzpicture}
\captionof{figure}{The three-block colouring. The two consecutive $B$'s
record distinct vertices in the same block. Their edge is the only one of colour $1$.}
\label{fig:giulio-threeblock}
\end{center}
Read the block word of a rainbow path. The edge of colour $1$ marks
the unique adjacent pair of equal letters. Delete one of these letters,
as in $ABBCA\mapsto ABCA$ in Figure~\ref{fig:giulio-threeblock}. The
remaining walk traverses each side of the triangle once and hence
returns to its starting block. Conversely, doubling any letter of such
a tour gives a rainbow word. For instance, $ABCA$ gives
\[
 AABCA,\qquad ABBCA,\qquad ABCCA,\qquad ABCAA.
\]
There are three starting blocks, two directions and four positions to
double. The adjacent pair identifies both the tour and the position, so
we count each word once. All five-letter words are equally likely, giving
\[
 R_5=\frac{3\cdot2\cdot4}{3^5}=\frac8{81}>\frac3{32}=U_5.\qedhere
\]
\end{proof}

To see the gain, recall that the two blocks for assigning palettes
are still $A\cup B$ and $C$, so
$p=2\cdot(2/3)\cdot(1/3)=4/9$ and $T=T'$. Lemma~\ref{lem:balance}
gives $\Prob(K=2)=10/27$. Since every rainbow path has two red edges,
\[
 \Prob(P_5\text{ is rainbow}\mid K=2)
 =\frac{8/81}{10/27}=\frac4{15}.
\]
With the same palette assignment, independent uniform draws would give
only $1/4$. The increase to $4/15$ suffices to pass the benchmark.
\[
 \frac{10}{27}\cdot\frac14=\frac5{54}<\frac3{32}
 <\frac8{81}=\frac{10}{27}\cdot\frac4{15}.
\]

\begin{proof}[Proof of Theorem~\ref{thm:classification}]
The stars $P_2,P_3$ are rainbow common, and Theorem~\ref{thm:P4}
gives the same conclusion for $P_4$. Theorem~\ref{thm:longpaths}
gives counterexamples for all paths with at least five edges, and
Theorem~\ref{thm:P5four} supplies the remaining counterexample.
\end{proof}

The triangle illustrates a difficulty with counting rainbow paths by
matching their outer colours. Keep the three interior vertices of the
path in Figure~\ref{fig:giulio-threeblock} fixed and place both endpoints
in the same block, first in $A$, then in $B$ and finally in $C$.
The inner colours are always $1$ and $4$. As in Lemma~\ref{lem:match},
relabel the last colour by the permutation $\pi=(1\,4)(2\,3)$,
which swaps the two inner colours and also the two unused colours.
\[
\begin{array}{c@{\qquad}l@{\qquad}l}
 A\edge{2}B\edge{1}B\edge{4}C\edge{3}A & \pi(3)=2 & \text{Rainbow}\\[4pt]
 B\edge{1}B\edge{1}B\edge{4}C\edge{4}B & \pi(4)=1 & \text{Two repeats}\\[4pt]
 C\edge{4}B\edge{1}B\edge{4}C\edge{1}C & \pi(1)=4 & \text{Same pair, opposite orders}
\end{array}
\]
These three examples illustrate the three ways in which a match can
occur. In the next section we shall distinguish their contributions to
the matching probability and use this decomposition to establish
rainbow commonness for every $q\ge5$.
\par}
\par
\section{The fifth colour}\label{sec:P5many}
{With four colours the triangle construction beats uniform
colouring on $P_5$. We now show that uniform colouring is optimal as soon
as we have at least five colours.
The key is to count the paths that contribute to a match without being
rainbow.}

\begin{samepage}{Fix a $q$-colour probability graphon $\W$ with $q\ge5$.
As in Section~\ref{sec:shortpaths}, the letters above the edges denote
their colours.}
\begingroup
\[
  L\edge{A}X\edge{I}Y\edge{J}X'\edge{B}L'.
\]
The positions \(L,X,Y,X',L'\) are independent and uniform on \([0,1]\).
Given these positions, the colours are independent. The probabilities
of colour \(i\) are \(W_i(L,X)\) for \(A\), \(W_i(X,Y)\) for \(I\),
\(W_i(Y,X')\) for \(J\), and \(W_i(X',L')\) for \(B\).
\par\endgroup\end{samepage}
{Read the two arms outwards from $Y$. Given $Y$, their ordered
colour pairs $(I,A)$ and $(J,B)$ are independent and identically distributed.
The path is rainbow exactly when each arm uses two distinct colours and
the two pairs have no colour in common.}

{Start with all paths on which both arms are bichromatic.
To count the rainbow paths, we must exclude those on which the arms
share a colour. Subtracting once for each shared colour removes a path
twice if the arms use the same unordered pair. We choose the relabelling
so that these identical pairs always give a match. Their probability
then appears in both counts and cancels when we combine them.}

{For $q\ge7$, concavity then gives the desired bound. For six
colours we bound the probability of identical pairs directly by reversing
an inner edge. For five colours we combine this estimate with a comparison
of the two arms' repeat probabilities, as in Lemma~\ref{lem:balance}.}

\begin{theorem}[Four edges]\label{thm:positive5}
For every $q\ge5$, $R_5\le U_5$, with equality exactly when $\W$ is colour-regular.
{In particular, $P_5$ is $q$-rainbow common for every $q\ge5$.}
\end{theorem}
\begingroup
\begin{proof}
For \(i\ne j\),
let \(\mu_{ij}(y)\) be the chance of the unordered pair \(\{i,j\}\) on an
arm rooted at \(y\). Conditioning on \(X=x\) gives
\[
  \mu_{ij}(y)=\Prob(\{I,A\}=\{i,j\}\mid Y=y)
    =\int_0^1\bigl[W_i(x,y)d_j(x)+W_j(x,y)d_i(x)\bigr]\,dx .
\]
The two terms account for the two orders. Write \(\mu_{ij}=\mu_{ij}(Y)=\mu_{ji}\).
The conditional probabilities of a bichromatic arm and {of a bichromatic arm containing} \(i\) are
\[
  s=\Prob(A\ne I\mid Y)=\sum_{i<j}\mu_{ij},\qquad
  a_i=\Prob(A\ne I,\ i\in\{A,I\}\mid Y)=\sum_{j\ne i}\mu_{ij}.
\]
Each pair is counted at both of its colours, so \(\sum_i a_i=2s\).
The probability of two identical bichromatic pairs is
\[
  D=\E\bigl[\Prob(A\ne I,\ B\ne J,\ \{A,I\}=\{B,J\}\mid Y)\bigr]
    =\E\sum_{i<j}\mu_{ij}^2,
\]
where the square comes from independence of the arms given \(Y\).
\par
\begingroup
\setlength{\abovedisplayskip}{5pt plus 2pt minus 2pt}
\setlength{\belowdisplayskip}{5pt plus 2pt minus 2pt}
\setlength{\belowdisplayshortskip}{3pt plus 2pt minus 1pt}
Among paths with two bichromatic arms, subtract once per shared colour,
then add back \(D\) because identical pairs have two shared colours.
In formulas, conditioning on \(Y\) gives
\begin{equation}
  \begin{aligned}
    R_5
      &=\Prob(A\ne I,\ B\ne J)
        -\sum_i\Prob(A\ne I,\ B\ne J,\ i\in\{A,I\}\cap\{B,J\})\\
      &\quad+\Prob(A\ne I,\ B\ne J,\ \{A,I\}=\{B,J\})\\
      &=\E\Bigl[\Prob(A\ne I,\ B\ne J\mid Y)
        -\sum\nolimits_i\Prob(A\ne I,\ B\ne J,\ i\in\{A,I\}\cap\{B,J\}\mid Y)\\
      &\qquad+\Prob(A\ne I,\ B\ne J,\ \{A,I\}=\{B,J\}\mid Y)\Bigr]\\
      &=\E\left[s^2-\sum_i a_i^2+\sum_{i<j}\mu_{ij}^2\right]
        =\E\left[s^2-\sum_i a_i^2\right]+D .
  \end{aligned}
  \label{eq:disjoint-pairs}
\end{equation}

\paragraph{Two match counts after relabelling.}
Choose \(\pi\) so that identical bichromatic pairs always give an outer
match. This puts the same \(D\) from \eqref{eq:disjoint-pairs} into the
match count, so we can eliminate it when we combine the two formulas.

If \(I=J\), use the identity permutation \(\pi(i)=i\) for every colour \(i\).
Then \(A=B=I\) matches two repeats, and \(A=B\ne I\) matches identical pairs.

If \(I=i\) and \(J=j\) with \(i\ne j\), swap \(i,j\) and put the other
\(q-2\) colours in a uniform random cycle using fresh randomness
given \(I,J\). As for \(P_4\), each colour on the cycle has a uniform
successor among the other colours there. The diagram gives the three
match cases when \(I\ne J\), with \(a,b\) distinct and outside \(\{i,j\}\).
\par\smallskip
{\centering
\renewcommand{\arraystretch}{1.45}%
\begin{tabular}{@{}l@{\quad}c@{\quad}l@{}}
Two repeats
  & \(\bullet\edge{i}\bullet\edge{i}\bullet\edge{j}\bullet\edge{j}\bullet\)
  & \(\pi(j)=i\) \\[1pt]
Same pair, opposite orders
  & \(\bullet\edge{j}\bullet\edge{i}\bullet\edge{j}\bullet\edge{i}\bullet\)
  & \(\pi(i)=j\) \\[1pt]
Rainbow
  & \(\bullet\edge{a}\bullet\edge{i}\bullet\edge{j}\bullet\edge{b}\bullet\)
  & \(\pi(b)=a\) with probability \(1/(q-3)\)
\end{tabular}
\par}
\smallskip
As in \eqref{eq:p4-matches} for \(P_4\), split the matches according
to whether \(A=I\). Whether or not \(I=J\), we have \(\pi(J)=I\), so a match with \(A=I\) means \(B=J\).
Given \(Y\), these two repeats occur independently with probability
\(1-s\) each. A match with \(A\ne I\) comes from an identical pair,
or from a rainbow path whose cycle sends \(B\) to \(A\).
This gives
\begin{equation}
  \begin{aligned}
    \Prob(A=\pi(B))
      &=\Prob(A=\pi(B),\ A=I)+\Prob(A=\pi(B),\ A\ne I)\\
      &=\E\bigl[\Prob(A=I,\ B=J\mid Y)\bigr]
        +\Prob(A\ne I,\ B\ne J,\ \{I,A\}=\{J,B\})\\
      &\quad+\frac{1}{q-3}\Prob(A,I,J,B\mbox{ all distinct})\\
      &={\E[(1-s)^2]}+D+\frac{R_5}{q-3}.
  \end{aligned}
  \label{eq:p5-matches}
\end{equation}

The second calculation has the same form as for \(P_4\). Given
\(X,Y,X',I,J,\pi\), the outer colours are independent with laws
\(d(X),d(X')\). The conditional identity \eqref{eq:match-bound} in
Lemma~\ref{lem:match} gives, after averaging,
\begin{equation}
  \begin{aligned}
    \Prob(A=\pi(B))
      &=\frac12\E\sum_i d_i(X)^2+\frac12\E\sum_i d_i(X')^2
        -\frac12\E\|d(X)-\pi d(X')\|^2\\
      &=\E(1-s)-\frac12\E\|d(X)-\pi d(X')\|^2 .
  \end{aligned}
  \label{eq:p5-match-square}
\end{equation}
For the last equality, condition on \(X\) alone. Then \(A\) and \(I\)
are independent with law \(d(X)\), so the first sum averages to
\(\Prob(A=I)\). Given \(Y\), the same arm repeats with probability \(1-s\),
so \(\Prob(A=I)=\E(1-s)\). The second sum works the same way for the
other arm.

Equating the match probabilities in \eqref{eq:p5-matches} and
\eqref{eq:p5-match-square} gives
\[
  {\E[(1-s)^2]}+D+\frac{R_5}{q-3}
    =\E(1-s)-\frac12\E\|d(X)-\pi d(X')\|^2 .
\]

\endgroup
\par
\paragraph{Cancel the identical-pair term.}
Substitute \(D=R_5-\E[s^2-\sum_i a_i^2]\) from \eqref{eq:disjoint-pairs}.
\[
  {\E[(1-s)^2]}+R_5-\E\left[s^2-\sum_i a_i^2\right]+\frac{R_5}{q-3}
    =\E(1-s)-\frac12\E\|d(X)-\pi d(X')\|^2 .
\]
Collect the two \(R_5\) terms and use \(s^2-(1-s)^2+(1-s)=s\) to get
\[
  \frac{q-2}{q-3}R_5
    =\E\left[s-\sum_i a_i^2\right]-\frac12\E\|d(X)-\pi d(X')\|^2 .
\]

\paragraph{Commonness and equality for seven or more colours.}
Since \(\sum_i a_i=2s\), Cauchy--Schwarz gives \(\sum_i a_i^2\ge4s^2/q\).
Write \(h_q(w)=w-4w^2/q\). In the difference \(U_5-R_5\), dropping
the nonnegative squared norm and applying this bound gives
\[
  \begin{aligned}
    U_5-R_5
      &= U_5-\frac{q-3}{q-2}\E\left[s-\sum_i a_i^2\right]
           +\frac{q-3}{2(q-2)}\E\|d(X)-\pi d(X')\|^2\\
      &\ge U_5-\frac{q-3}{q-2}\E\left[s-\sum_i a_i^2\right]
       \ge U_5-\frac{q-3}{q-2}\E h_q(s).
  \end{aligned}
\]
The mean of \(s\) is the probability that an arm has distinct colours, so
\[
  \E s=1-\E\sum_i d_i(X)^2
    =1-\frac1q-\sum_i\E\left[\left(d_i(X)-\frac1q\right)^2\right]
    \le 1-\frac1q .
\]
For \(q\ge7\), the maximum of \(h_q\) is at
\(q/8>1-1/q\), so \(h_q\) is strictly increasing on \([0,1-1/q]\).
Jensen's inequality followed by monotonicity gives
\[
  U_5-R_5\ge U_5-\frac{q-3}{q-2}\,h_q(\E s)
      \ge U_5-\frac{q-3}{q-2}\,h_q(1-1/q)=0 .
\]
Equality forces \(\E s=1-1/q\), so the squared deviations vanish
and \(\W\) is colour-regular.

\paragraph{A quadratic bound from the aligned square.}
{At \(q=5,6\), the maximum of \(h_q\) occurs at \(q/8<1-1/q\).
To handle these palettes, keep the \(I\)-th coordinate of the squared
distance in \eqref{eq:p5-match-square}. Write \(T=d_I(X)\) and
\(T'=d_J(X')\) for the left and right repeat probabilities. Because
\(\pi(J)=I\), the \(I\)-th coordinate contributes \((T-T')^2\).
Given \(Y\), the two arms give independent copies of \(T\), each with
mean \(1-s\). Expanding the square and then averaging gives}
\begingroup
\[
  \tfrac12\E(T-T')^2=\E T^2-{\E[(1-s)^2]} .
\]
\endgroup
{Compare \eqref{eq:p5-matches} with \eqref{eq:p5-match-square},
keeping this coordinate in the second count. The term \({\E[(1-s)^2]}\)
cancels, leaving}
\[
  D+\frac{R_5}{q-3}\le \E T-\E T^2 .
\]
{By \eqref{eq:disjoint-pairs} and \(\sum_i a_i^2\ge4s^2/q\),
we also have \(R_5-D\le(1-4/q)\E s^2\). Add the two inequalities and use
conditional Jensen, since \(s=\E[1-T\mid Y]\) and \(1-4/q>0\). Then}
\begingroup
\[
  \frac{q-2}{q-3}R_5
    \le \E[T-T^2]+\left(1-\frac4q\right)\E s^2
    \le \E\!\left[T-T^2+\left(1-\frac4q\right)(1-T)^2\right].
\]
\endgroup
{Factoring the last integrand yields}
\begin{equation}
  R_5\le\E F_q(T),\qquad
  F_q(t)=\frac{q-3}{q-2}h_q(1-t)
        =\frac{q-3}{q-2}(1-t)\left[1-\frac4q(1-t)\right].
  \label{eq:quadratic-bound}
\end{equation}

\par
\paragraph{Bound identical pairs by reversing the inner edge.}
{For five and six colours,%
\space \(F_q(1/q)=U_5\), but \(F_q\) is increasing near \(1/q\).
The lower bound \(\E T\ge 1/q\) therefore does not suffice.
To obtain a second bound in \(T\) with negative slope at \(1/q\), we return to \(D=\E\sum_{i<j}\mu_{ij}^2\).
Given \(X,Y,I\), the arm can use the pair \(\{i,j\}\) only if its inner
colour is \(i\) or \(j\). In those two cases the outer edge needs colour
\(j\) or \(i\), respectively. Thus the conditional probability is
\(\nu_{ij}=\ind_{\{I=i\}}d_j(X)+\ind_{\{I=j\}}d_i(X)\).
Averaging over \(X,I\) given \(Y\) gives \(\mu_{ij}\).
The event \(I\in\{i,j\}\) has conditional probability \(d_i(Y)+d_j(Y)\).
Cauchy--Schwarz on that event gives}
\begin{equation}
  \mu_{ij}^2\le (d_i(Y)+d_j(Y))\,\E[\nu_{ij}^2\mid Y] .
  \label{eq:supported-cs}
\end{equation}
{For a fixed \(I\), only the pairs \(\{I,j\}\) can contribute.
Sum \eqref{eq:supported-cs} over unordered pairs and take expectations.
In the resulting sum, exchange \(X\) and \(Y\). The joint law is unchanged
because the density with \(I=i\) is \(W_i(x,y)=W_i(y,x)\). Thus}
\begin{align}
  D &\le \E\sum_{j\ne I}\bigl(d_I(Y)+d_j(Y)\bigr)d_j(X)^2 \notag\\
    &= \E\sum_{j\ne I}\bigl(d_I(X)+d_j(X)\bigr)d_j(Y)^2 .
  \label{eq:reverse}
\end{align}
{The reversal puts the squared degree at \(Y\), where we can use
the conditional arm probabilities \(s\) and \(a_j\).
Given \(X,Y,I\) with \(I\ne j\), the remaining factor is the chance that
\(A\) is \(I\) or \(j\).%
\space Thus for each fixed \(j\), conditioning on \(Y\) gives the contribution
\[
  d_j(Y)^2\,\Prob\bigl(I\ne j,\ A\in\{I,j\}\mid Y\bigr).
\]}

\medskip
\noindent
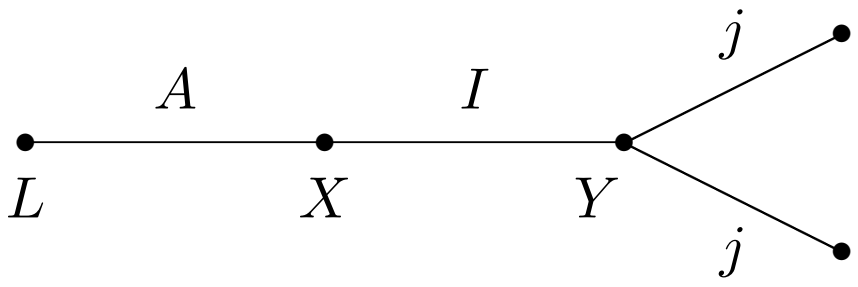
\begin{minipage}{0.42\linewidth}
\centering
\setlength{\unitlength}{0.9mm}%
\begin{picture}(72,23)
  \put(6,12){\rule{44\unitlength}{0.35pt}}
  \qbezier(50,12)(58,16)(66,20)
  \qbezier(50,12)(58,8)(66,4)
  \put(6,12){\makebox(0,0){\(\scriptstyle\bullet\)}}
  \put(28,12){\makebox(0,0){\(\scriptstyle\bullet\)}}
  \put(50,12){\makebox(0,0){\(\scriptstyle\bullet\)}}
  \put(66,20){\makebox(0,0){\(\scriptstyle\bullet\)}}
  \put(66,4){\makebox(0,0){\(\scriptstyle\bullet\)}}
  \put(6,8){\makebox(0,0){\(L\)}}
  \put(28,8){\makebox(0,0){\(X\)}}
  \put(48,8){\makebox(0,0){\(Y\)}}
  \put(17,16){\makebox(0,0){\(A\)}}
  \put(39,16){\makebox(0,0){\(I\)}}
  \put(58,20){\makebox(0,0){\(j\)}}
  \put(58,4){\makebox(0,0){\(j\)}}
\end{picture}
\end{minipage}%
\hfill
\begin{minipage}{0.55\linewidth}
{{Given \(Y\), the two fresh edges are independent of each other and
of the arm. Both have colour \(j\) with probability \(d_j(Y)^2\).}
For the original arm, count repeats and bichromatic arms
containing \(j\). These disjoint classes include every arm with \(I=j\).
Removing those arms leaves \(I\ne j,\ A\in\{I,j\}\), with probability
\(1-s+a_j-d_j(Y)\) given \(Y\). Summing over \(j\) gives}
\end{minipage}
\begin{equation}
  D\le\E\left[(1-s)\sum_i d_i(Y)^2
                      +\sum_i a_i d_i(Y)^2-\sum_i d_i(Y)^3\right].
  \label{eq:fork}
\end{equation}

\paragraph{A cubic bound from the fork.}
{Insert \eqref{eq:fork} into \eqref{eq:disjoint-pairs} and
complete the square in each \(a_i\),
\(-a_i^2+a_i d_i(Y)^2=d_i(Y)^4/4-(a_i-d_i(Y)^2/2)^2\).
Write \(z=\sum_i d_i(Y)^2\). The shifted entries sum to \(2s-z/2\),
so the sum of their squares is at least \((2s-z/2)^2/q\).
The law of \(I\) given \(X\) gives
\(\E T^k=\E\sum_i d_i(Y)^{k+1}\), since \(X,Y\) have the same law.
The cubic and quartic degree sums therefore give}
\begin{equation}
  R_5\le \E\left[s^2+(1-s)z-\frac1q(2s-z/2)^2\right]
        -\E T^2+\frac14\E T^3 .
  \label{eq:before-polynomial}
\end{equation}

{Set \(c=1-s=\E[T\mid Y]\). The other quantity \(z\) has the law
of \(\E[T\mid X]\).
Indeed, \(\E[T\mid X]=\sum_i d_i(X)^2\), the same sum evaluated at \(X\)
in place of \(Y\). Thus \(c\) and \(z\) have mean \(\E T\) and, by Jensen,
second moment at most \(\E T^2\). Substitute \(s=1-c\) in
\eqref{eq:before-polynomial} to expand the bracket as}
\begingroup
\[
  1-\frac4q+\left(\frac8q-2\right)c+\frac2q z
  +\left(1-\frac4q\right)c^2
  +\left(1-\frac2q\right)cz-\frac{z^2}{4q}.
\]
\endgroup
{Use \(2cz\le c^2+z^2\). The new square coefficients,
\(3/2-5/q\) and \(1/2-5/(4q)\), are positive. Take expectations
and bound both second moments by \(\E T^2\) to obtain}
\begin{equation}
  R_5\le \E G_q(T),\qquad
  G_q(t)=1-\frac4q+\left(\frac{10}{q}-2\right)t
           +\left(1-\frac{25}{4q}\right)t^2+\frac{t^3}{4}.
  \label{eq:cubic-bound}
\end{equation}

\par
\paragraph{Commonness and equality for six colours.}
{Compare the cubic bound \eqref{eq:cubic-bound} with the
benchmark by expanding \(G_6\) about the uniform repeat probability \(1/6\).}
\[
  G_6(t)-U_5
   =-\frac{47}{144}\left(t-\frac16\right)
     +\left(\frac1{24}+\frac t4\right)\left(t-\frac16\right)^2 .
\]
{{Given \(X\), the index \(I\) has distribution \(d(X)\) and
\(T=d_I(X)\).} Use \(d_i(X)\le1\) and the adjacent agreement
identity \eqref{eq:p4-adjacent-agreement} to obtain}
\[
  \begin{aligned}
    \E\left[\left(T-\frac16\right)^2\right]
      &=\sum_i\E\left[d_i(X)\left(d_i(X)-\frac16\right)^2\right]\\
      &\le\sum_i\E\left[\left(d_i(X)-\frac16\right)^2\right]
        =\E T-\frac16 .
  \end{aligned}
\]
{Since \(0\le T\le1\), the coefficient of the square is at most
\(7/24\). Averaging the expansion and applying \eqref{eq:cubic-bound} gives}
\begingroup
\[
 U_5-R_5\ge -\E[G_6(T)-U_5]\ge \frac5{144}\left(\E T-\frac16\right).
\]
\endgroup
{The last factor is the sum of the mean squared degree deviations.
It is nonnegative, and equality forces colour-regularity.}

\paragraph{Five colours and the weights \(3:8\).}
{At \(t=1/5\), both bounds equal \(U_5=24/125\).
The slopes of \(F_5\) and \(G_5\) there are \(14/75\) and \(-7/100\).
Multiply the quadratic bound by \(3\) and the cubic bound by \(8\)
so the linear terms cancel. Factoring the difference from \(11U_5\) gives}
\begin{equation}
  11U_5-3F_5(t)-8G_5(t)
  =2\left(\frac75-t\right)\left(t-\frac15\right)^2 .
  \label{eq:five-blend}
\end{equation}
{Both bounds apply to the same \(T\). By \eqref{eq:quadratic-bound},
\eqref{eq:cubic-bound} and \eqref{eq:five-blend},}
\begingroup
\[
  11(U_5-R_5)\ge\E[11U_5-3F_5(T)-8G_5(T)]
       =2\E[(7/5-T)(T-1/5)^2]\ge0 .
\]
\endgroup
{The factor \(7/5-T\) is positive, so equality requires \(T=1/5\)
almost surely. {Thus \(\E T=1/5\). Since \(\E T=1-\E s\), the formula for
\(\E s\) above shows that the mean squared degree deviations vanish.
Hence \(\W\) is colour-regular.}}

Conversely, for any \(q\ge5\), if \(\W\) is colour-regular, integrating
out the leaves contributes \(1/q\) per edge. Each prescribed colour
word has probability \(q^{-4}\), so summing over the distinct-colour
words gives \(R_5=U_5\).
\end{proof}
\endgroup

\begin{proof}[Proof of Theorem~\ref{thm:P5many}]
Theorem~\ref{thm:P5four} gives $R_5>U_5$ for a four-colour graphon.
By Theorem~\ref{thm:positive5}, $R_5\le U_5$ for every $q$-colour graphon
with $q\ge5$.
\end{proof}

\par
\section{Equality and a random graph application}\label{sec:model}
{Nonnegative combinations of rainbow densities of $q$-rainbow
common graphs generate replica-symmetric families of coloured exponential
random graph models. In the replica-symmetric regime the variational
maximizers are constant probability graphons. Here the uniform graphon
is the unique maximizer, so large samples concentrate around it.
Rainbow common graphs give such families at every admissible palette.}

\paragraph{The variational problem.}
{We use the coloured exponential random graph models studied by
Bhattacharya, Ganguly and the present authors~\cite{BDGZ}. They assign
exponential weights to edge colourings of $K_n$. Here the weights depend on
a linear combination of rainbow densities.}
We take a fixed finite collection $H_1,\ldots,H_L$ and a palette $q$
admissible for each graph. For nonnegative coefficients $\beta_b$ set
{\[
 T(\mathbf W)=\sum_{b=1}^{L}\beta_b R_{H_b,q}(\mathbf W).
\]}
Each term sums over all injective assignments of colours to the edges of
$H_b$. {For a complete graph $G$ on $[n]$ with edge colours in $[q]$,
let $\W_G$ be the step graphon defined in~\eqref{eq:step-graphon}.
The partition function and the probability of sampling $G$ are}
\[
 Z_n=\sum_G \exp\{n^2 T(\W_G)\},\qquad
 \Prob_n(G)=Z_n^{-1}\exp\{n^2T(\W_G)\}.
\]
{The sum runs over all such edge-coloured graphs $G$.}
With $0\log0=0$, put
\[
 \mathcal I(\W)=\int_{[0,1]^2}\sum_{i=1}^{q}W_i(x,y)\log W_i(x,y)\,dx\,dy .
\]
The statistic $T$ is bounded and continuous in the coloured cut distance.
The variational formula of \cite[Theorem~3.3]{BDGZ}, based on
the large deviation principle of \cite{DionigiZucalLDP}, gives
\[
 \lim_{n\to\infty}\frac{1}{n^2}\log Z_n
 =\sup_{\W}\big\{T(\W)-\tfrac12\mathcal I(\W)\big\}.
\]
The supremum runs over all $q$-colour probability graphons.
{Here $-\mathcal I(\mathbf W)$ is the average Shannon entropy of
the edge-colour distribution. The factor $1/2$ reflects the
$\binom n2\sim n^2/2$ unordered edges.%
\space When each $H_b$ is $q$-rainbow common, the uniform graphon
maximizes every term of $T$. Only this graphon attains the maximum
average entropy $\log q$, since equality requires the uniform distribution
at almost every pair of positions.}

\begin{corollary}\label{cor:model}
{Suppose each $H_b$ is a star, a disjoint union of stars, $P_4$
or $P_5$, and $q$ is admissible for each $H_b$, with $q\ge5$ if $P_5$ is included.
For any nonnegative coefficients $\beta_b$, the uniform graphon
$\mathbf U^{(q)}$ is the unique variational maximizer up to null sets, and}
\[
 \lim_{n\to\infty}\frac1{n^2}\log Z_n
 =\sum_{b=1}^L \beta_b \frac{(q)_{|E(H_b)|}}{q^{|E(H_b)|}}
   +\tfrac12\log q .
\]
\end{corollary}
\begin{proof}
{De Silva et al.~\cite[Lemma~3.3 and Theorem~3.4]{DeSilva} cover
stars and their disjoint unions, and Theorems~\ref{thm:P4} and~\ref{thm:positive5}
cover $P_4$ and $P_5$. Thus each $H_b$ is $q$-rainbow common. For $q\ge2$,
\cite[Proposition~3.17]{BDGZ} gives the conclusion for the nonnegative
combination $T$. For $q=1$ the sole colouring gives the formula directly.}
\end{proof}
{A typical large sample therefore resembles an independent uniform
$q$-colouring of $K_n$ in coloured cut distance. For every fixed $\varepsilon>0$,
the probability that the sample's step graphon is farther than $\varepsilon$
from $\mathbf U^{(q)}$ in that distance decays exponentially in
$n^2$~\cite[Corollary~3.4]{BDGZ}.}

\par
\paragraph{Four colours.}
For the single interaction $\beta R_{P_5,4}$, the deterministic graphon
of Theorem~\ref{thm:P5four} has zero entropy. Its variational value is
$8\beta/81$, whereas the uniform graphon gives $3\beta/32+\tfrac12\log4$.
Since $8/81-3/32=13/2592$, the uniform graphon cannot maximize the
objective when
\[
 \beta>\frac{1296}{13}\log 4 .
\]
At equality the two candidates tie. This comparison alone does not
determine the sharp threshold.

\par

\begingroup
\section*{{Disclosure on AI Use}}
We used large language models to {help} explore mathematical ideas, develop
and refine proofs, check calculations, and draft and revise the exposition.
We used OpenAI's Astra and Sol models through ChatGPT and Codex.
The authors assume {full} responsibility for all content.
\par\endgroup

\begingroup
\section*{Acknowledgements}
We thank Bhaswar B. Bhattacharya for valuable discussions{, for helping us
identify interesting problems} and for his thoughtful suggestions.
\par\endgroup

\begingroup\small\raggedright

\endgroup

\end{document}